\documentclass[reqno]{amsart}

\usepackage{amscd,amsmath,amssymb,amsthm}
\usepackage{tikz}
\usetikzlibrary{arrows.meta}
\usepackage[pdfpagemode=UseNone,pdfstartview=FitH,hypertexnames=false]{hyperref}

\newcommand{\abs}[1]{\left|#1\right|}
\newcommand{\bgset}[1]{\big\{#1\big\}}
\newcommand{\E}{\mathcal E}
\newcommand{\EL}{\mathcal E_L}
\newcommand{\Ea}{\mathcal E_{L,\alpha}}
\newcommand{\eps}{\varepsilon}
\newcommand{\Fucik}{Fu\v{c}\'{\i}k}
\newcommand{\HH}{\mathbb H(\Omega)}
\newcommand{\halfthin}{\kern 0.08333em}
\newcommand{\half}{\frac{1}{2}}
\newcommand{\hquad}{\hspace{0.08in}}
\newcommand{\id}{\mathrm{id}}
\newcommand{\incl}{\subset}
\newcommand{\norm}[2][]{\left\|#2\right\|_{#1}}
\renewcommand{\o}{\text{o}}
\newcommand{\PS}[1]{$(\text{PS})_{#1}$}
\newcommand{\pnorm}[1]{\left|#1\right|_2}
\newcommand{\R}{\mathbb R}
\newcommand{\restr}[2]{\left.#1\right|_{#2}}
\newcommand{\seq}[1]{\left(#1\right)}
\newcommand{\set}[1]{\left\{#1\right\}}
\newcommand{\vol}[1]{\left|#1\right|}
\newcommand{\wto}{\rightharpoonup}

\newenvironment{enumroman}{\begin{enumerate}

}{\end{enumerate}}

\theoremstyle{plain}
\newtheorem{corollary}{Corollary}[section]
\newtheorem{lemma}[corollary]{Lemma}
\newtheorem{proposition}[corollary]{Proposition}
\newtheorem{theorem}[corollary]{Theorem}

\theoremstyle{definition}

\theoremstyle{remark}
\newtheorem{remark}[corollary]{Remark}

\numberwithin{equation}{section}

\title[Jumping nonlinearities for the logarithmic Laplacian]
{Critical growth problems with jumping nonlinearities for the logarithmic Laplacian}

\author{Rakesh Arora}
\address{Department of Mathematical Sciences, Indian Institute of Technology (IIT-BHU), Varanasi, Uttar Pradesh 221005, India}
\email{rakesh.mat@iitbhu.ac.in}

\author{Tuhina Mukherjee}
\address{Department of Mathematics, Indian Institute of Technology Jodhpur, Jodhpur, Rajasthan 342030, India}
\email{tuhina@iitj.ac.in}

\author{Kanishka Perera}
\address{Department of Mathematics, Florida Institute of Technology, Melbourne, FL 32901, USA}
\email{kperera@fit.edu}


\begin{document}

\begin{abstract}
We study the Dirichlet problem
\[
L_\Delta u = bu^+ - au^- + \mu\, u \ln\halfthin (1 + |u|) \hquad \text{in } \Omega, \quad u = 0 \hquad \text{in } \R^N \setminus \Omega
\]
for the logarithmic Laplacian $L_\Delta$ in a bounded domain $\Omega \subset \R^N$, where $(a,b) \in \R^2$ and $0 < \mu < 4/N$. The perturbation $u \ln\halfthin (1 + |u|)$ is of critical growth for $L_\Delta$, and $4/N$ is the reciprocal of the sharp constant in the logarithmic Sobolev inequality. We obtain a nontrivial solution whenever $(a,b)$ lies below the minimal curve or on or above the maximal curve of the Dancer-\Fucik\ spectrum of $L_\Delta$ in any of the squares $(\lambda_{l-1},\lambda_{l+1})^2$, $l \ge 2$, as well as in the square $(- \infty,\lambda_1)^2$ and in $[\lambda_1,\lambda_2)^2$. In particular, the problem has a nontrivial solution for every $a = b \in \R$, including the resonant values $a = b = \lambda_l$. There is no restriction on the dimension, and no estimate of the minimax levels is needed since the associated functional satisfies the Palais-Smale condition at every level. The main new ingredient is a splitting estimate for the critical term near the origin, which replaces the usual requirement that the perturbation be of lower order there.
\end{abstract}

\maketitle

\section{Introduction}

For $s \in (0,1)$, the fractional Laplacian $(- \Delta)^s$ has Fourier symbol $|\xi|^{2s}$, and the {\em logarithmic Laplacian} $L_\Delta$ is the pseudo-differential operator with symbol $2 \ln |\xi|$, which arises as the derivative
\[
L_\Delta u = \restr{\frac{d}{ds}\, (- \Delta)^s\, u}{s = 0^+}
\]
for $u \in C^\infty_c(\R^N)$. Chen and Weth \cite{MR3995092} developed the variational framework for the Dirichlet problem and studied the associated eigenvalue problem. The operator $L_\Delta$ appears naturally in the small order asymptotics of fractional problems, see \cite{Angeles-Saldana-2023, Jarohs-Saldana-Weth-2020, Santamaria-Saldana-2022}, and its regularity theory has been studied in \cite{Lara-Saldana-2022, Santamaria-Rios-Saldana-2024, Sen}. Operators of order near zero were also studied by Correa and de Pablo \cite{CorreaDePablo2018}, and the logarithmic $p$-Laplacian was introduced by Dyda, Jarohs, and Sk \cite{MR5039463}. A notable difference from the fractional Laplacian is that the first Dirichlet eigenvalue of $L_\Delta$ need not be positive, so that the associated quadratic form need not be positive definite.

In this paper we study the problem
\begin{equation} \label{P}
\left\{\begin{aligned}
L_\Delta u & = bu^+ - au^- + \mu\, u \ln\halfthin (1 + |u|) && \text{in } \Omega\\[7.5pt]
u & = 0 && \text{in } \R^N \setminus \Omega,
\end{aligned}\right.
\tag{$P$}
\end{equation}
where $\Omega \subset \R^N$, $N \ge 1$ is a bounded domain with Lipschitz boundary, $(a,b) \in \R^2$, $\mu > 0$, and $u^\pm = \max \set{\pm u,0}$. The energy space of $L_\Delta$ is embedded continuously but not compactly in the Orlicz space generated by $t^2 \ln\halfthin (e + |t|)$ (see Arora, Giacomoni, and Vaishnavi \cite{AGV25} and Arora, Giacomoni, Hajaiej, and Vaishnavi \cite{AroGiaHajVai-2025}), and therefore the perturbation $u \ln\halfthin (1 + |u|)$, which behaves like $u \ln |u|$ at infinity, is of critical growth. The relevant threshold is $\mu < 4/N$, the reciprocal of the sharp constant $N/4$ in the logarithmic Sobolev inequality \eqref{logsob} below. Problem \eqref{P} with $a = b$ is a logarithmic analogue of the Br\'{e}zis-Nirenberg problem \cite{MR709644}, and related problems for $L_\Delta$ were studied in \cite{AGV25}.

When $a \ne b$, the term $bu^+ - au^-$ is a jumping nonlinearity, and the solvability of \eqref{P} is governed by the Dancer-\Fucik\ spectrum of $L_\Delta$ rather than by its eigenvalues alone. Recall that the Dancer-\Fucik\ spectrum of $L_\Delta$ is the set $\Sigma$ of points $(a,b) \in \R^2$ for which the problem
\begin{equation} \label{Fucik}
\left\{\begin{aligned}
L_\Delta u & = bu^+ - au^- && \text{in } \Omega\\[7.5pt]
u & = 0 && \text{in } \R^N \setminus \Omega
\end{aligned}\right.
\end{equation}
has a nontrivial weak solution. Dancer \cite{MR499709, MR628124} and \Fucik\ \cite{MR0447688} recognized the significance of this set for problems with jumping nonlinearities, and its structure for the Laplacian has been studied extensively (see, e.g., \cite{MR1181350, MR1269657, MR1322614} and the references therein). For the logarithmic Laplacian, the Dancer-\Fucik\ spectrum was studied recently by Arora and Mukherjee \cite{Arora-Mukherjee}.

Let $\lambda_1 < \lambda_2 < \cdots$ denote the {\em distinct} Dirichlet eigenvalues of $L_\Delta$ in $\Omega$ (see Section \ref{sec:prelim}). Since \eqref{Fucik} reduces to the eigenvalue problem when $a = b$, $\Sigma$ contains the points $(\lambda_l,\lambda_l)$, and it also contains the lines $\set{\lambda_1} \times \R$ and $\R \times \set{\lambda_1}$ since the first eigenfunctions have constant sign. For $l \ge 2$, set
\[
Q_l = (\lambda_{l-1},\lambda_{l+1}) \times (\lambda_{l-1},\lambda_{l+1}).
\]
Applying the abstract theory of Perera and Schechter \cite[Chapter 4]{MR3012848}, which goes back to Schechter \cite{MR1322614}, to a shifted operator gives the following description of $\Sigma$ in $Q_l$ (see Section \ref{sec:fucik}).

\begin{theorem} \label{thm:curves}
Let $\Omega \subset \R^N$ be a bounded Lipschitz domain and let $l \ge 2$. Then there are two continuous and strictly decreasing functions
\[
\nu_{l-1}, \mu_l : (\lambda_{l-1},\lambda_{l+1}) \to (\lambda_{l-1},\lambda_{l+1})
\]
such that
\begin{enumroman}
\item $\nu_{l-1}(a) \le \mu_l(a)$ for all $a \in (\lambda_{l-1},\lambda_{l+1})$,
\item $\nu_{l-1}(\lambda_l) = \lambda_l = \mu_l(\lambda_l)$,
\item $(a,\nu_{l-1}(a)) \in \Sigma$ and $(a,\mu_l(a)) \in \Sigma$ for all $a \in (\lambda_{l-1},\lambda_{l+1})$,
\item if $(a,b) \in Q_l$ and either $b < \nu_{l-1}(a)$ or $b > \mu_l(a)$, then $(a,b) \notin \Sigma$.
\end{enumroman}
\end{theorem}

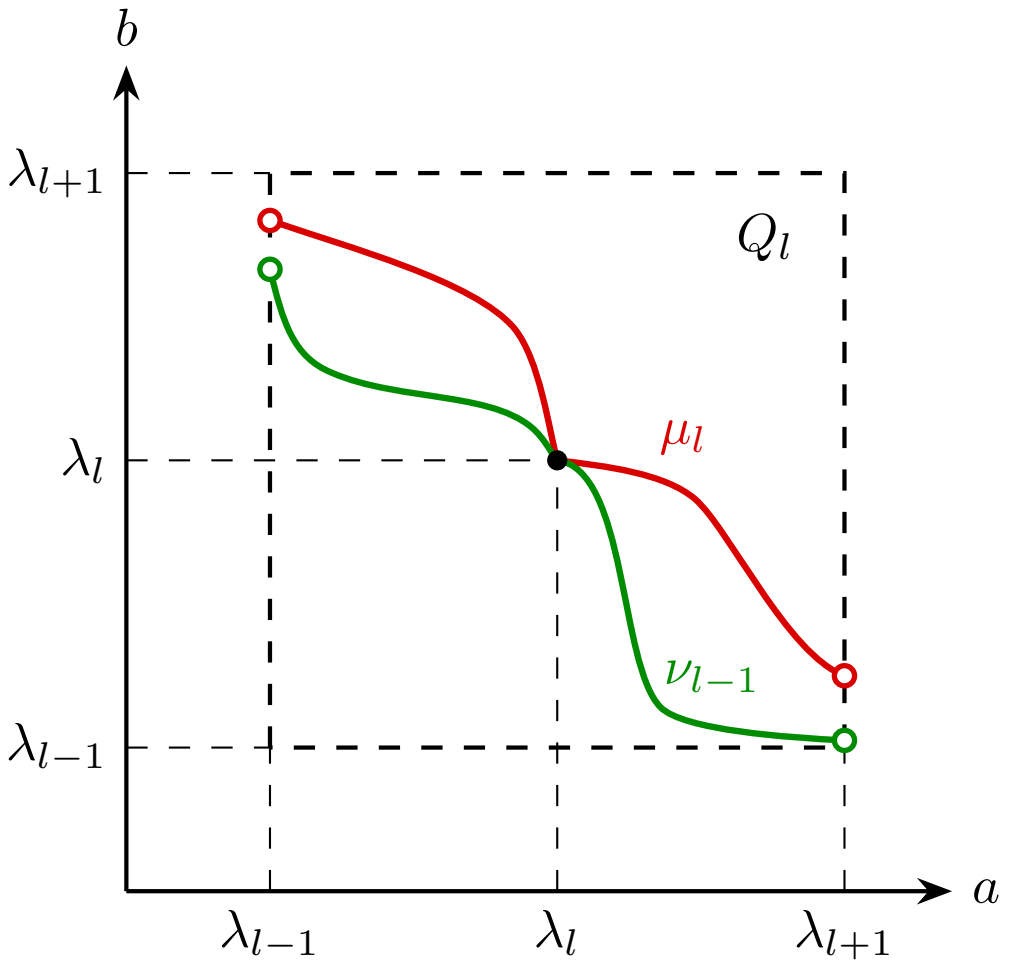
\begin{figure}[htbp]
\centering
\begin{tikzpicture}[scale=0.95, >=Stealth,
    guide/.style={thin, dash pattern=on 4pt off 4pt},
    boundary/.style={thick, dash pattern=on 4pt off 4pt},
    spectral curve/.style={line width=1.2pt, line cap=round, line join=round}]
\draw[->, line width=0.8pt] (0,0) -- (5.75,0) node[right] {$a$};
\draw[->, line width=0.8pt] (0,0) -- (0,5.75) node[above] {$b$};
\draw[boundary] (1,1) rectangle (5,5);
\draw[guide] (0,1) -- (1,1);
\draw[guide] (0,3) -- (3,3);
\draw[guide] (0,5) -- (1,5);
\draw[guide] (1,0) -- (1,1);
\draw[guide] (3,0) -- (3,3);
\draw[guide] (5,0) -- (5,1);
\node[below] at (1,0) {$\lambda_{l-1}$};
\node[below] at (3,0) {$\lambda_l$};
\node[below] at (5,0) {$\lambda_{l+1}$};
\node[left] at (0,1) {$\lambda_{l-1}$};
\node[left] at (0,3) {$\lambda_l$};
\node[left] at (0,5) {$\lambda_{l+1}$};
\draw[spectral curve, red!85!black]
    (1,4.67) .. controls (1.55,4.48) and (2.42,4.25) .. (2.70,3.92)
    .. controls (2.88,3.70) and (2.94,3.22) .. (3,3)
    .. controls (3.34,2.96) and (3.75,2.91) .. (3.96,2.73)
    .. controls (4.20,2.52) and (4.60,1.65) .. (5,1.50);
\draw[spectral curve, green!55!black]
    (1,4.33) .. controls (1.09,3.96) and (1.16,3.72) .. (1.43,3.61)
    .. controls (1.91,3.40) and (2.62,3.49) .. (2.88,3.17)
    .. controls (2.94,3.10) and (2.97,3.03) .. (3,3)
    .. controls (3.49,2.94) and (3.43,1.57) .. (3.72,1.28)
    .. controls (3.88,1.12) and (4.60,1.07) .. (5,1.05);
\foreach \x/\y in {1/4.67,5/1.50}{\draw[red!85!black, line width=1pt, fill=white] (\x,\y) circle[radius=2pt];}
\foreach \x/\y in {1/4.33,5/1.05}{\draw[green!55!black, line width=1pt, fill=white] (\x,\y) circle[radius=2pt];}
\fill (3,3) circle[radius=2pt];
\node[text=red!85!black] at (3.88,3.16) {$\mu_l$};
\node[text=green!55!black] at (4.08,1.48) {$\nu_{l-1}$};
\node at (4.45,4.55) {$Q_l$};
\end{tikzpicture}
\caption{The minimal curve $\nu_{l-1}$ (green) and the maximal curve $\mu_l$ (red) of the Dancer-\Fucik\ spectrum in $Q_l$. Within $Q_l$, points of $\Sigma$ can lie only on or between these curves.}
\label{fig:fucik}
\end{figure}

Thus, $\nu_{l-1}$ and $\mu_l$ are the minimal and maximal curves of $\Sigma$ in $Q_l$, see Figure \ref{fig:fucik}. Points of $Q_l$ strictly between the two curves may or may not belong to $\Sigma$.

Our main results are the following.

\begin{theorem} \label{thm:below}
Let $\Omega \subset \R^N$ be a bounded Lipschitz domain, let $0 < \mu < 4/N$, and let $l \ge 2$. If $(a,b) \in Q_l$ and $b < \nu_{l-1}(a)$, then problem \eqref{P} has a nontrivial weak solution.
\end{theorem}

\begin{theorem} \label{thm:above}
Let $\Omega \subset \R^N$ be a bounded Lipschitz domain, let $0 < \mu < 4/N$, and let $l \ge 2$. If $(a,b) \in Q_l$ and $b \ge \mu_l(a)$, then problem \eqref{P} has a nontrivial weak solution.
\end{theorem}

\begin{theorem} \label{thm:first}
Let $\Omega \subset \R^N$ be a bounded Lipschitz domain and let $0 < \mu < 4/N$. Then problem \eqref{P} has a nontrivial weak solution in each of the following cases.
\begin{enumroman}
\item $\max \set{a,b} < \lambda_1$.
\item $\lambda_1 \le \min \set{a,b}$ and $\max \set{a,b} < \lambda_2$.
\end{enumroman}
\end{theorem}

\begin{remark} \label{rem:diagonal}
On the diagonal $a = b = \lambda$, Theorems \ref{thm:below}--\ref{thm:first} give a nontrivial solution of the problem
\[
\left\{\begin{aligned}
L_\Delta u & = \lambda u + \mu\, u \ln\halfthin (1 + |u|) && \text{in } \Omega\\[7.5pt]
u & = 0 && \text{in } \R^N \setminus \Omega
\end{aligned}\right.
\]
for {\em every} $\lambda \in \R$. Indeed, $\lambda < \lambda_1$ and $\lambda \in [\lambda_1,\lambda_2)$ are covered by Theorem \ref{thm:first}. For $l \ge 2$, since $\nu_{l-1}$ and $\mu_l$ are strictly decreasing and $\nu_{l-1}(\lambda_l) = \lambda_l = \mu_l(\lambda_l)$, we have $\lambda < \nu_{l-1}(\lambda)$ for $\lambda \in (\lambda_{l-1},\lambda_l)$ and $\lambda \ge \mu_l(\lambda)$ for $\lambda \in [\lambda_l,\lambda_{l+1})$, so Theorems \ref{thm:below} and \ref{thm:above} apply. When $\lambda$ is not an eigenvalue, this solution can also be obtained from \cite[Theorem 1.5]{ArMuPe} with $p = 2$, since $f(t) = \mu t\, [\ln\halfthin (1 + |t|) - \ln^+ |t|]$ satisfies hypotheses $(f_1)$--$(f_4)$ there. The resonant cases $\lambda = \lambda_l$ are not covered by \cite{ArMuPe}.
\end{remark}

\begin{remark} \label{rem:power}
It is instructive to compare these results with those of Perera and Sportelli \cite{Perera-Sportelli-2023} for the corresponding problem with the critical Sobolev exponent,
\[
- \Delta u = bu^+ - au^- + |u|^{2^\ast - 2}\, u \hquad \text{in } \Omega, \quad u = 0 \hquad \text{on } \partial \Omega.
\]
There the Palais-Smale condition holds only below the level $S^{N/2}/N$, and the minimax levels have to be estimated below this threshold by means of concentrating Talenti functions, which forces the restrictions $N \ge 4$ for the region below $\nu_{l-1}$ and $N \ge 5$ for the region above $\mu_l$. In the present logarithmic setting, the associated functional satisfies the Palais-Smale condition at {\em every} level when $\mu < 4/N$ by \cite[Theorem 1.1]{ArMuPe}, so no level estimates are needed and there is no restriction on $N$. On the other hand, the abstract existence results in \cite{Perera-Sportelli-2023} assume that the potential of the perturbation is $\o(\norm{u}^2)$ as $u \to 0$. This fails here since
\[
\int_\Omega u^2 \ln\halfthin (1 + |u|)\, dx \ne \o(\norm{u}^2) \hquad \text{as } \norm{u} \to 0
\]
by \cite[Remark 4.3]{ArMuPe}. Lemma \ref{lem:positivity} below replaces this assumption. It shows that the critical term costs only the factor $1 - \mu N/4$ on the part of a sequence that concentrates, and this is enough for the linking geometry on the {\em full} regions of Theorems \ref{thm:below} and \ref{thm:above}.
\end{remark}

The paper is organized as follows. Section \ref{sec:prelim} recalls the variational framework. Section \ref{sec:fucik} explains how the abstract theory of \cite[Chapter 4]{MR3012848} applies to $L_\Delta$ and proves Theorem \ref{thm:curves}. Section \ref{sec:estimates} contains the compactness of the associated functional and the estimates near the origin and at infinity, and Section \ref{sec:proofs} proves Theorems \ref{thm:below}--\ref{thm:first} using the linking theorems of \cite{Perera-Sportelli-2023}.

\section{Preliminaries} \label{sec:prelim}

Let $\Omega \subset \R^N$ be a bounded Lipschitz domain. Following Chen and Weth \cite{MR3995092}, let
\[
\HH = \set{u \in L^2(\R^N) : u = 0 \text{ in } \R^N \setminus \Omega,\, \norm{u} < \infty},
\]
where $\norm{u} = \E(u,u)^{1/2}$ and
\[
\E(u,v) = \frac{c_N}{2} \iint\limits_{\substack{x, y \in \R^N\\[1pt] |x - y| \le 1}} \frac{(u(x) - u(y))(v(x) - v(y))}{|x - y|^N}\, dydx, \qquad c_N = \pi^{-N/2}\, \Gamma(N/2).
\]
Then $\HH$ is a Hilbert space and the embedding $\HH \hookrightarrow L^2(\Omega)$ is compact \cite{MR3995092}. We denote by $\pnorm{\cdot}$ the norm in $L^2(\Omega)$. The quadratic form associated with $L_\Delta$ is
\begin{equation} \label{EL}
\EL(u,v) = \E(u,v) - c_N \iint\limits_{\substack{x, y \in \R^N\\[1pt] |x - y| > 1}} \frac{u(x)\, v(y)}{|x - y|^N}\, dydx + \rho_N \int_{\R^N} uv\, dx, \quad u, v \in \HH,
\end{equation}
where $\rho_N = 2 \ln 2 + \psi(N/2) - \gamma$, $\psi = \Gamma'/\Gamma$ is the digamma function, and $\gamma = - \Gamma'(1)$ is the Euler-Mascheroni constant. Since $|x - y|^{-N} < 1$ on the domain of integration of the double integral in \eqref{EL} and $\int_\Omega |u|\, dx \le \vol{\Omega}^{1/2} \pnorm{u}$,
\begin{equation} \label{remainder}
\abs{\EL(u,v) - \E(u,v)} \le C_0 \pnorm{u} \pnorm{v} \quad \forall u, v \in \HH, \qquad C_0 := c_N \vol{\Omega} + |\rho_N|.
\end{equation}
We say that $u \in \HH$ is a {\em weak solution} of \eqref{P} if
\[
\EL(u,v) = \int_\Omega \big[bu^+ - au^- + \mu\, u \ln\halfthin (1 + |u|)\big]\, v\, dx \quad \forall v \in \HH,
\]
and weak solutions of \eqref{Fucik} are defined similarly.

By \cite[Theorem 1.4]{MR3995092}, the Dirichlet eigenvalue problem
\begin{equation} \label{eigen}
\left\{\begin{aligned}
L_\Delta u & = \lambda u && \text{in } \Omega\\[7.5pt]
u & = 0 && \text{in } \R^N \setminus \Omega
\end{aligned}\right.
\end{equation}
has a sequence of eigenvalues tending to $+ \infty$ whose eigenfunctions form an orthonormal basis of $L^2(\Omega)$, the first eigenvalue is simple, and the associated eigenfunctions have constant sign. Unlike for the fractional Laplacian, the first eigenvalue may be negative. We denote by
\[
\lambda_1 < \lambda_2 < \cdots < \lambda_l < \cdots
\]
the {\em distinct} eigenvalues, by $E_l$ the eigenspace of $\lambda_l$, and by $\varphi_1 > 0$ a first eigenfunction. Set
\[
N_l = \bigoplus_{j=1}^l E_j, \qquad M_l = N_l^\perp \cap \HH, \qquad l \ge 1,
\]
where $\perp$ refers to the inner product of $L^2(\Omega)$, and $M_0 = \HH$.

Fix
\begin{equation} \label{alpha}
\alpha \ge C_0
\end{equation}
and set
\[
\Ea(u,v) = \EL(u,v) + \alpha \int_\Omega uv\, dx, \qquad \norm[\alpha]{u} = \Ea(u,u)^{1/2}, \qquad u, v \in \HH.
\]
By \eqref{remainder} and \eqref{alpha},
\begin{equation} \label{equiv}
\norm{u}^2 \le \norm[\alpha]{u}^2 \le \norm{u}^2 + 2 \alpha \pnorm{u}^2 \quad \forall u \in \HH,
\end{equation}
so $\norm[\alpha]{\cdot}$ is an equivalent Hilbert norm on $\HH$. Moreover, $\HH = N_l \oplus M_l$ is an orthogonal decomposition with respect to both the inner product of $L^2(\Omega)$ and $\Ea$, and
\begin{equation} \label{eigen-ineq}
\norm[\alpha]{v}^2 \le (\lambda_l + \alpha) \pnorm{v}^2 \quad \forall v \in N_l, \qquad \norm[\alpha]{w}^2 \ge (\lambda_{l+1} + \alpha) \pnorm{w}^2 \quad \forall w \in M_l
\end{equation}
for $l \ge 0$, where the first inequality is vacuous for $l = 0$. Note that $\lambda_1 + \alpha > 0$ by \eqref{equiv}.

For $(a,b) \in \R^2$, set
\begin{multline} \label{I}
I(u,a,b) = \EL(u,u) - a \pnorm{u^-}^2 - b \pnorm{u^+}^2\\[5pt]
= \norm[\alpha]{u}^2 - (a + \alpha) \pnorm{u^-}^2 - (b + \alpha) \pnorm{u^+}^2, \quad u \in \HH,
\end{multline}
where the second expression follows from $\pnorm{u}^2 = \pnorm{u^+}^2 + \pnorm{u^-}^2$. Weak solutions of \eqref{Fucik} are precisely the critical points of $I(\cdot,a,b)$, which is positive homogeneous of degree $2$. Let
\[
G(t) = \int_0^t \tau \ln\halfthin (1 + |\tau|)\, d\tau = \frac{t^2}{2}\, \ln\halfthin (1 + |t|) - \frac{t^2}{4} + \frac{|t|}{2} - \frac{1}{2}\, \ln\halfthin (1 + |t|), \quad t \in \R.
\]
Then $G$ is even, nonnegative, and convex since $G''(t) = \ln\halfthin (1 + |t|) + |t|/(1 + |t|) \ge 0$, and
\begin{equation} \label{G-props}
0 \le G(t) \le \frac{t^2}{2}\, \ln\halfthin (1 + |t|), \qquad \lim_{t \to 0}\, \frac{G(t)}{t^2} = 0, \qquad \lim_{|t| \to \infty}\, \frac{G(t)}{t^2} = + \infty,
\end{equation}
where the first inequality holds since $\tau \mapsto \ln\halfthin (1 + \tau)$ is nondecreasing on $[0,\infty)$. The variational functional associated with \eqref{P} is
\begin{equation} \label{J}
J(u) = \half\, I(u,a,b) - \mu \int_\Omega G(u)\, dx, \quad u \in \HH.
\end{equation}

\section{The Dancer-\Fucik\ spectrum} \label{sec:fucik}

Since $\Ea$ is a closed, symmetric, and coercive form on $\HH$, which is dense in $L^2(\Omega)$, there is a unique self-adjoint operator $A = L_\Delta + \alpha$ in $L^2(\Omega)$ such that $D(A^{1/2}) = \HH$ and $(A^{1/2}u,A^{1/2}v) = \Ea(u,v)$ for all $u, v \in \HH$ (see Kato \cite[Theorems VI.2.1 and VI.2.23]{MR1335452}). Its spectrum consists of the eigenvalues $\lambda_l + \alpha > 0$, $l \ge 1$, with the eigenspaces $E_l$, and $A^{-1}$ is compact since the embedding $\HH \hookrightarrow L^2(\Omega)$ is compact. The maps $u \mapsto u^+$ and $u \mapsto - u^-$ are positive homogeneous monotone potential operators on $L^2(\Omega)$ whose sum is the identity and which are orthogonal to each other. Finally, every $w \in M_1 \setminus \set{0}$ satisfies $w^\pm \ne 0$ since $\int_\Omega w \varphi_1\, dx = 0$ and $\varphi_1 > 0$ in $\Omega$. So $A$ satisfies all the hypotheses of \cite[Chapter 4]{MR3012848} with $H = L^2(\Omega)$ and $D = \HH$ endowed with the norm $\norm[\alpha]{\cdot}$. The functional $I(\cdot,a,b)$ in \eqref{I} is the functional $I(\cdot,a + \alpha,b + \alpha)$ of \cite[Section 4.4]{MR3012848} for the operator $A$, and $(a,b) \in \Sigma$ if and only if $(a + \alpha,b + \alpha)$ belongs to the \Fucik\ spectrum of $A$.

\begin{proof}[Proof of Theorem \ref{thm:curves}]
Let $\nu^A_{l-1}$ and $\mu^A_l$ be the functions given by \cite[Theorem 4.7.9]{MR3012848} for the operator $A$ in the square $(\lambda_{l-1} + \alpha,\lambda_{l+1} + \alpha)^2$, and set
\[
\nu_{l-1}(a) = \nu^A_{l-1}(a + \alpha) - \alpha, \qquad \mu_l(a) = \mu^A_l(a + \alpha) - \alpha, \qquad a \in (\lambda_{l-1},\lambda_{l+1}).
\]
The conclusions now follow from \cite[Theorem 4.7.9]{MR3012848} and the relation between $\Sigma$ and the \Fucik\ spectrum of $A$ noted above.
\end{proof}

\begin{remark}
By Theorem \ref{thm:curves} $(iii)$ and $(iv)$,
\begin{gather*}
\nu_{l-1}(a) = \min \bgset{b \in (\lambda_{l-1},\lambda_{l+1}) : (a,b) \in \Sigma},\\[5pt]
\mu_l(a) = \max \bgset{b \in (\lambda_{l-1},\lambda_{l+1}) : (a,b) \in \Sigma},
\end{gather*}
so $\nu_{l-1}$ and $\mu_l$ do not depend on the choice of $\alpha$ in \eqref{alpha}.
\end{remark}

The proofs of Theorems \ref{thm:below} and \ref{thm:above} use the following facts from \cite[Section 4.7]{MR3012848}, which we restate in the present notation.

\begin{proposition} \label{prop:theta-tau}
Let $l \ge 2$ and $(a,b) \in Q_l$.
\begin{enumroman}
\item There is a positive homogeneous map $\theta = \theta(\cdot,a,b) \in C(M_{l-1},N_{l-1})$ such that
\[
I(\theta(w) + w,a,b) = \sup_{v \in N_{l-1}}\, I(v + w,a,b) \quad \forall w \in M_{l-1}.
\]
Moreover, $\theta(w_j) \to \theta(w)$ whenever $w_j \to w$ in $L^2(\Omega)$, $w_j, w \in M_{l-1}$, and if $b < \nu_{l-1}(a)$, then there exists $n > 0$ such that
\begin{equation} \label{theta-pos}
I(\theta(w) + w,a,b) \ge n \norm[\alpha]{w}^2 \quad \forall w \in M_{l-1}.
\end{equation}
\item There is a positive homogeneous map $\tau = \tau(\cdot,a,b) \in C(N_l,M_l)$ such that
\[
I(v + \tau(v),a,b) = \inf_{w \in M_l}\, I(v + w,a,b) \quad \forall v \in N_l.
\]
Moreover, if $b \ge \mu_l(a)$, then
\begin{equation} \label{tau-neg}
I(v + \tau(v),a,b) \le 0 \quad \forall v \in N_l.
\end{equation}
\end{enumroman}
\end{proposition}

\begin{proof}
The existence of $\theta$ and $\tau$ is \cite[Proposition 4.7.1]{MR3012848}, and the continuity of $\theta$ with respect to the norm of $L^2(\Omega)$ is \cite[(4.28)]{MR3012848}. Write $n_{l-1}$ and $m_l$ for the quantities defined in \cite[Section 4.7]{MR3012848} for the operator $A$, evaluated at $(a + \alpha,b + \alpha)$ and at the corresponding points of the curves. If $b < \nu_{l-1}(a)$, then $n_{l-1}(a,\nu_{l-1}(a)) = 0$ by \cite[Lemma 4.7.8 $(i)$]{MR3012848}, and hence $n := n_{l-1}(a,b) > 0$ by \cite[Proposition 4.7.5 $(i)(a)$]{MR3012848}. Then \eqref{theta-pos} follows from \cite[(4.42)]{MR3012848} and the positive homogeneity of $\theta$ and $I$. If $b = \mu_l(a)$, then $m_l(a,b) = 0$ by \cite[Lemma 4.7.8 $(ii)$]{MR3012848}, and if $b > \mu_l(a)$, then $m_l(a,b) < 0$ by \cite[Proposition 4.7.5 $(ii)(a)$]{MR3012848}. In either case, \eqref{tau-neg} follows from \cite[(4.43)]{MR3012848} and positive homogeneity.
\end{proof}

\section{Compactness and the geometry of \texorpdfstring{$J$}{J}} \label{sec:estimates}

\subsection{Compactness}

The functional $J$ is the functional $\Phi$ of \cite{ArMuPe} with $p = 2$, $\alpha = 0$, and
\begin{equation} \label{f}
f(t) = bt^+ - at^- + \mu t\, [\ln\halfthin (1 + |t|) - \ln^+ |t|],
\end{equation}
where $\ln^+ t = \max \set{\ln t,0}$. Indeed, for $p = 2$ the operator $L_{\Delta_p}$ of \cite{MR5039463, ArMuPe} reduces to $L_\Delta$ and its form to $\EL$, and the primitive of $f$ is
\[
F(t) = \half\, \big[b\, (t^+)^2 + a\, (t^-)^2\big] + \mu\, [G(t) - G^+(t)],
\]
where $G^+(t) = \half\, t^2 \ln^+ |t| - \frac{1}{4}\, (t^2 - 1)^+$,
and $J(u) = \half\, \EL(u,u) - \int_\Omega F(u)\, dx - \mu \int_\Omega G^+(u)\, dx$. In particular, $J \in C^1(\HH,\R)$ by \cite[Lemma 4.3]{AroGiaHajVai-2025}, and its critical points are precisely the weak solutions of \eqref{P}.

\begin{proposition} \label{prop:PS}
If $0 < \mu < 4/N$, then $J$ satisfies the {\em \PS{c}} condition for all $c \in \R$.
\end{proposition}

\begin{proof}
We verify the hypotheses $(f_1)$--$(f_3)$ of \cite[Theorem 1.1]{ArMuPe}. Clearly, $f$ is bounded on bounded sets. For $|t| > 1$, $\ln\halfthin (1 + |t|) - \ln |t| = \ln\halfthin (1 + 1/|t|) \le 1/|t|$, so $|f(t)| \le (|a| + |b|)\, |t| + \mu$ and hence $f(t)/(t \ln |t|) \to 0$ as $|t| \to \infty$. Finally, $t\, (bt^+ - at^-) = b\, (t^+)^2 + a\, (t^-)^2$, while
\[
t^2 \ln\halfthin (1 + |t|) - 2G(t) = \frac{t^2}{2} - |t| + \ln\halfthin (1 + |t|), \qquad t^2 \ln^+ |t| - 2G^+(t) = \half\, (t^2 - 1)^+,
\]
so
\[
tf(t) - 2F(t) = \mu \left[\frac{t^2}{2} - |t| + \ln\halfthin (1 + |t|) - \half\, (t^2 - 1)^+\right].
\]
For $|t| \le 1$, the right-hand side is nonnegative since $\tau \mapsto \tau^2/2 - \tau + \ln\halfthin (1 + \tau)$ vanishes at $0$ and has the nonnegative derivative $\tau^2/(1 + \tau)$ on $[0,\infty)$. For $|t| > 1$, it equals $\mu\, [1/2 - |t| + \ln\halfthin (1 + |t|)] \ge - \mu\, |t| \ge - \mu t^2/4 - \mu$. So $(f_3)$ holds with $\delta = \mu/2 < \mu$ and $c_0 = \mu$, and \cite[Theorem 1.1]{ArMuPe} gives the conclusion.
\end{proof}

\subsection{The critical term near the origin}

We recall the sharp logarithmic Sobolev inequality
\begin{equation} \label{logsob}
\frac{4}{N} \int_\Omega u^2 \ln |u|\, dx \le \EL(u,u) + \frac{4}{N} \pnorm{u}^2 \ln \pnorm{u} + k_0 \pnorm{u}^2 \quad \forall u \in \HH \setminus \set{0},
\end{equation}
where $k_0 = k_0(N)$ is a constant (see \cite[Theorem 2.5]{AroGiaHajVai-2025} and \cite[Proposition 3.8]{Santamaria-Saldana-2022}). The constant $N/4$ is sharp \cite[Remark 4.3]{ArMuPe}.

\begin{lemma} \label{lem:log}
For all $u \in \HH$,
\[
\int_\Omega u^2 \ln\halfthin (1 + |u|)\, dx \le \frac{N}{4}\, \EL(u,u) + \pnorm{u}^2 \ln \pnorm{u} + \frac{Nk_0}{4} \pnorm{u}^2 + \vol{\Omega}^{1/2} \pnorm{u},
\]
where $s^2 \ln s$ is interpreted as $0$ for $s = 0$.
\end{lemma}

\begin{proof}
We may assume that $u \ne 0$. Since $\ln\halfthin (1 + \tau) = \ln \tau + \ln\halfthin (1 + 1/\tau) \le \ln \tau + 1/\tau$ for $\tau > 0$,
\[
\int_\Omega u^2 \ln\halfthin (1 + |u|)\, dx \le \int_\Omega u^2 \ln |u|\, dx + \int_\Omega |u|\, dx,
\]
and the conclusion follows from \eqref{logsob} and the H\"{o}lder inequality.
\end{proof}

The next lemma shows that, along a sequence that is rescaled to the origin, the critical term only sees the part of the sequence that does not converge strongly.

\begin{lemma} \label{lem:concentration}
Let $r_j \to 0^+$ and let $v_j \wto v$ in $\HH$. Set $h_j = v_j - v$. Then
\[
\limsup_{j \to \infty}\, \frac{1}{r_j^2} \int_\Omega G(r_j v_j)\, dx \le \frac{N}{8}\, \limsup_{j \to \infty}\, \EL(h_j,h_j).
\]
\end{lemma}

\begin{proof}
Since the embedding $\HH \hookrightarrow L^2(\Omega)$ is compact, $h_j \to 0$ in $L^2(\Omega)$. Fix $\eps > 0$ and set $K_\eps = (1 + \eps)/\eps$. Since $G$ is convex and
\[
r_j v_j = \frac{\eps}{1 + \eps}\, K_\eps r_j v + \frac{1}{1 + \eps}\, (1 + \eps)\, r_j h_j,
\]
we have
\begin{equation} \label{convex-split}
G(r_j v_j) \le \frac{\eps}{1 + \eps}\, G(K_\eps r_j v) + \frac{1}{1 + \eps}\, G((1 + \eps)\, r_j h_j).
\end{equation}
For large $j$, $K_\eps r_j \le 1$, and then \eqref{G-props} gives
\[
0 \le \frac{G(K_\eps r_j v)}{r_j^2} \le \frac{K_\eps^2}{2}\, v^2 \ln\halfthin (1 + |v|),
\]
where the right-hand side is integrable by Lemma \ref{lem:log}. Since $G(t)/t^2 \to 0$ as $t \to 0$, the left-hand side tends to $0$ pointwise, so
\[
\frac{1}{r_j^2} \int_\Omega G(K_\eps r_j v)\, dx \to 0
\]
by the dominated convergence theorem. For large $j$, we also have $(1 + \eps)\, r_j \le 1$, and then \eqref{G-props} gives
\[
\frac{G((1 + \eps)\, r_j h_j)}{(1 + \eps)\, r_j^2} \le \frac{1 + \eps}{2}\, h_j^2 \ln\halfthin (1 + (1 + \eps)\, r_j |h_j|) \le \frac{1 + \eps}{2}\, h_j^2 \ln\halfthin (1 + |h_j|).
\]
By Lemma \ref{lem:log},
\[
\int_\Omega h_j^2 \ln\halfthin (1 + |h_j|)\, dx \le \frac{N}{4}\, \EL(h_j,h_j) + \o(1)
\]
since $\pnorm{h_j} \to 0$ and $s^2 \ln s \to 0$ as $s \to 0^+$. Combining these estimates with \eqref{convex-split} gives
\[
\limsup_{j \to \infty}\, \frac{1}{r_j^2} \int_\Omega G(r_j v_j)\, dx \le \frac{(1 + \eps)\, N}{8}\, \limsup_{j \to \infty}\, \EL(h_j,h_j),
\]
and letting $\eps \to 0$ completes the proof.
\end{proof}

The following positivity lemma replaces the condition that the perturbation be of lower order near the origin. Recall that a subset $K$ of $\HH$ is a cone if $tu \in K$ for all $u \in K$ and $t \ge 0$.

\begin{lemma} \label{lem:positivity}
Let $0 < \mu < 4/N$ and let $K \incl \HH$ be a weakly sequentially closed cone. Assume that there exists $c_K > 0$ such that
\begin{equation} \label{cone-pos}
I(u,a,b) \ge c_K \norm[\alpha]{u}^2 \quad \forall u \in K.
\end{equation}
Then there exists $\rho_K > 0$ such that
\[
J(u) \ge \frac{1}{4}\, \min \set{c_K,1 - \frac{\mu N}{4}} \norm[\alpha]{u}^2 \quad \forall u \in K \text{ with } \norm[\alpha]{u} \le \rho_K.
\]
\end{lemma}

\begin{proof}
Set $m = \min \set{c_K,1 - \mu N/4} > 0$. It suffices to show that
\begin{equation} \label{liminf}
\liminf_{j \to \infty}\, \frac{J(u_j)}{\norm[\alpha]{u_j}^2} \ge \frac{m}{2}
\end{equation}
for every sequence $\seq{u_j} \incl K \setminus \set{0}$ with $r_j := \norm[\alpha]{u_j} \to 0$. Passing to a subsequence, we may assume that the lower limit in \eqref{liminf} is a limit and that $v_j := u_j/r_j$ converges weakly in $\HH$ to some $v$. Then $v_j \in K$ and $\norm[\alpha]{v_j} = 1$, so $v \in K$ and $\norm[\alpha]{v} \le 1$, and $v_j \to v$ in $L^2(\Omega)$ by the compactness of the embedding $\HH \hookrightarrow L^2(\Omega)$. Set $h_j = v_j - v$. Since $h_j \wto 0$ in $\HH$,
\[
\norm[\alpha]{h_j}^2 = \norm[\alpha]{v_j}^2 - \norm[\alpha]{v}^2 - 2\, \Ea(v,h_j) = 1 - \norm[\alpha]{v}^2 + \o(1),
\]
and since $v_j^\pm \to v^\pm$ in $L^2(\Omega)$, \eqref{I} gives
\[
I(v_j,a,b) = I(v,a,b) + \norm[\alpha]{h_j}^2 + \o(1) = I(v,a,b) + 1 - \norm[\alpha]{v}^2 + \o(1).
\]
Moreover, $\EL(h_j,h_j) = \norm[\alpha]{h_j}^2 - \alpha \pnorm{h_j}^2 \to 1 - \norm[\alpha]{v}^2$, so Lemma \ref{lem:concentration} gives
\[
\limsup_{j \to \infty}\, \frac{1}{r_j^2} \int_\Omega G(r_j v_j)\, dx \le \frac{N}{8}\, (1 - \norm[\alpha]{v}^2).
\]
Since $J(u_j)/r_j^2 = \half\, I(v_j,a,b) - \mu\, r_j^{-2} \int_\Omega G(r_j v_j)\, dx$ by the homogeneity of $I$, combining these with \eqref{cone-pos} gives
\begin{multline*}
\lim_{j \to \infty}\, \frac{J(u_j)}{r_j^2} \ge \half\, I(v,a,b) + \half \left(1 - \frac{\mu N}{4}\right) (1 - \norm[\alpha]{v}^2)\\[5pt]
\ge \half\, c_K \norm[\alpha]{v}^2 + \half \left(1 - \frac{\mu N}{4}\right) (1 - \norm[\alpha]{v}^2) \ge \frac{m}{2}
\end{multline*}
since $0 \le \norm[\alpha]{v}^2 \le 1$.
\end{proof}

\begin{remark}
The point of Lemma \ref{lem:positivity} is that the loss caused by the critical term is confined to the concentrating part $h_j$, on which $I(\cdot,a,b)$ reduces to $\EL$ since $h_j \to 0$ in $L^2(\Omega)$. The weak limit $v$ stays in $K$, where \eqref{cone-pos} applies, and the critical term contributes nothing there. By \cite[Remark 4.3]{ArMuPe}, the factor $1 - \mu N/4$ cannot be improved.
\end{remark}

\subsection{The behaviour at infinity}

\begin{lemma} \label{lem:infinity}
Let $K \incl \HH$ be a cone such that $\set{u \in K : \norm[\alpha]{u} = 1}$ is compact. Then $J(u) \to - \infty$ as $\norm[\alpha]{u} \to \infty$, $u \in K$. In particular, $J$ is bounded from above on $K$.
\end{lemma}

\begin{proof}
Suppose that there are $u_j \in K$ with $t_j := \norm[\alpha]{u_j} \to \infty$ and $J(u_j) \ge - C$ for some constant $C$. Passing to a subsequence, $\xi_j := u_j/t_j \to \xi$ in $\HH$ with $\norm[\alpha]{\xi} = 1$, and $\xi_j \to \xi$ a.e.\! in $\Omega$. The set $D = \set{x \in \Omega : \xi(x) \ne 0}$ has positive measure, and $t_j\, |\xi_j(x)| \to \infty$ for a.e.\! $x \in D$. By \eqref{G-props} and Fatou's lemma,
\[
\liminf_{j \to \infty}\, \frac{1}{t_j^2} \int_\Omega G(t_j \xi_j)\, dx \ge \int_D \liminf_{j \to \infty}\, \xi_j^2\, \frac{G(t_j \xi_j)}{(t_j \xi_j)^2}\, dx = + \infty.
\]
On the other hand, $I(\xi_j,a,b) \to I(\xi,a,b)$. So
\[
\frac{J(u_j)}{t_j^2} = \half\, I(\xi_j,a,b) - \frac{\mu}{t_j^2} \int_\Omega G(t_j \xi_j)\, dx \to - \infty,
\]
a contradiction. Since $\set{u \in K : \norm[\alpha]{u} \le R} = \set{t \xi : \xi \in K,\, \norm[\alpha]{\xi} = 1,\, t \in [0,R]}$ is compact for every $R > 0$ and $J$ is continuous, $J$ is bounded from above on $K$.
\end{proof}

\section{Proofs of the main results} \label{sec:proofs}

We will use the following linking theorems of Perera and Sportelli \cite{Perera-Sportelli-2023}. Let $X$ be a Banach space and let $X = N \oplus M$ be a direct sum decomposition with $N$ finite dimensional and $M$ closed and nontrivial. Denote by $\mathcal H$ the class of homeomorphisms $h$ of $X$ onto itself such that $h$ and $h^{-1}$ map bounded sets into bounded sets, and let $E \in C^1(X,\R)$.

\begin{theorem}[{\cite[Theorem 1.1]{Perera-Sportelli-2023}}] \label{thm:link1}
Let $\theta \in C(M,N)$ be positive homogeneous. Assume that there exist $\rho > 0$ and $e \in X \setminus N$ such that
\[
\sup_{v \in N}\, E(v) < \inf_{u \in A}\, E(u), \qquad \sup_{u \in Q}\, E(u) < \infty,
\]
where $A = \set{\theta(w) + w : w \in M,\, \norm{w} = \rho}$ and $Q = \set{v + se : v \in N,\, s \ge 0}$. Then
\[
\inf_{u \in A}\, E(u) \le c := \inf_{h \in \widetilde{\mathcal H}}\, \sup_{u \in h(Q)}\, E(u) \le \sup_{u \in Q}\, E(u),
\]
where $\widetilde{\mathcal H} = \set{h \in \mathcal H : \restr{h}{N} = \id}$. If, in addition, $E$ satisfies the {\em \PS{c}} condition, then $c$ is a critical value of $E$.
\end{theorem}

\begin{theorem}[{\cite[Theorem 1.2]{Perera-Sportelli-2023}}] \label{thm:link2}
Let $\tau \in C(N,M)$ be positive homogeneous and let $B = \set{v + \tau(v) : v \in N}$. Assume that there exist $\rho > 0$ and $e \in X \setminus B$ with $- e \notin B$ such that
\[
\sup_{u \in B}\, E(u) < \inf_{w \in A}\, E(w), \qquad \sup_{u \in Q}\, E(u) < \infty,
\]
where $A = \set{w \in M : \norm{w} = \rho}$ and $Q = \set{u + se : u \in B,\, s \ge 0}$. Then
\[
\inf_{w \in A}\, E(w) \le c := \inf_{h \in \widetilde{\mathcal H}}\, \sup_{u \in h(Q)}\, E(u) \le \sup_{u \in Q}\, E(u),
\]
where $\widetilde{\mathcal H} = \set{h \in \mathcal H : \restr{h}{B} = \id}$. If, in addition, $E$ satisfies the {\em \PS{c}} condition, then $c$ is a critical value of $E$.
\end{theorem}

Throughout this section, $X = \HH$ is endowed with the norm $\norm[\alpha]{\cdot}$, so that the decompositions $\HH = N_l \oplus M_l$ are orthogonal, and $0 < \mu < 4/N$. In each case below we obtain a critical value $c > 0$ of $J$ from Proposition \ref{prop:PS}, and the corresponding critical point is a nontrivial weak solution of \eqref{P} since $J(0) = 0$.

\begin{proof}[Proof of Theorem \ref{thm:below}]
We apply Theorem \ref{thm:link1} with $N = N_{l-1}$, $M = M_{l-1}$, and $\theta = \theta(\cdot,a,b)$ as in Proposition \ref{prop:theta-tau} $(i)$. Since $(a,b) \in Q_l$, $\min \set{a,b} > \lambda_{l-1}$, so \eqref{I} and \eqref{eigen-ineq} give
\[
I(v,a,b) \le (\lambda_{l-1} + \alpha) \pnorm{v}^2 - (\min \set{a,b} + \alpha) \pnorm{v}^2 \le 0 \quad \forall v \in N_{l-1}.
\]
Since $G \ge 0$ and $J(0) = 0$, it follows that $\sup_{N_{l-1}} J = 0$.

Let $K = \set{\theta(w) + w : w \in M_{l-1}}$. Since $\theta$ is positive homogeneous, $K$ is a cone. To see that $K$ is weakly sequentially closed, let $u_j = \theta(w_j) + w_j \wto u$ in $\HH$. Since the orthogonal projection $P$ onto $M_{l-1}$ is weakly continuous, $w_j = Pu_j \wto Pu =: w$ in $\HH$, so $w_j \to w$ in $L^2(\Omega)$. Then $\theta(w_j) \to \theta(w)$ in $L^2(\Omega)$ by Proposition \ref{prop:theta-tau} $(i)$, and hence in $\HH$ since $N_{l-1}$ is finite dimensional. So $u = \theta(w) + w \in K$. Since $\theta$ is continuous and positive homogeneous, there exists $C \ge 1$ such that $\norm[\alpha]{\theta(w) + w}^2 = \norm[\alpha]{\theta(w)}^2 + \norm[\alpha]{w}^2 \le C^2 \norm[\alpha]{w}^2$ for all $w \in M_{l-1}$ (see \cite[Proposition 4.3.1]{MR3012848}). Since $b < \nu_{l-1}(a)$, \eqref{theta-pos} then gives \eqref{cone-pos} with $c_K = n/C^2$. Lemma \ref{lem:positivity} now gives $\rho_K > 0$ and $m > 0$ such that $J(u) \ge m \norm[\alpha]{u}^2/4$ for $u \in K$ with $\norm[\alpha]{u} \le \rho_K$. Taking $\rho = \rho_K/C$ in Theorem \ref{thm:link1}, every $u = \theta(w) + w \in A$ satisfies $\rho \le \norm[\alpha]{u} \le \rho_K$, so
\[
\inf_{u \in A}\, J(u) \ge \frac{m \rho^2}{4} > 0 = \sup_{v \in N_{l-1}}\, J(v).
\]

Fix $e \in M_{l-1} \setminus \set{0}$. Then $Q = \set{v + se : v \in N_{l-1},\, s \ge 0}$ is a closed cone in the finite dimensional space $N_{l-1} \oplus \R e$, so $\sup_Q J < \infty$ by Lemma \ref{lem:infinity}. By Proposition \ref{prop:PS} and Theorem \ref{thm:link1}, $J$ has a critical value $c \ge m \rho^2/4 > 0$.
\end{proof}

\begin{proof}[Proof of Theorem \ref{thm:above}]
We apply Theorem \ref{thm:link2} with $N = N_l$, $M = M_l$, and $\tau = \tau(\cdot,a,b)$ as in Proposition \ref{prop:theta-tau} $(ii)$. Since $b \ge \mu_l(a)$, \eqref{tau-neg} and $G \ge 0$ give $J \le 0$ on $B = \set{v + \tau(v) : v \in N_l}$, and $0 \in B$, so $\sup_B J = 0$.

Since $(a,b) \in Q_l$, $\max \set{a,b} < \lambda_{l+1}$, so \eqref{I} and \eqref{eigen-ineq} give
\begin{multline*}
I(w,a,b) \ge \norm[\alpha]{w}^2 - (\max \set{a,b} + \alpha)^+ \pnorm{w}^2\\[5pt]
\ge \left(1 - \frac{(\max \set{a,b} + \alpha)^+}{\lambda_{l+1} + \alpha}\right) \norm[\alpha]{w}^2 \quad \forall w \in M_l.
\end{multline*}
So the closed subspace $K = M_l$ satisfies the hypotheses of Lemma \ref{lem:positivity}, and hence $\inf_A J > 0 = \sup_B J$ for $A = \set{w \in M_l : \norm[\alpha]{w} = \rho}$ with $\rho > 0$ sufficiently small.

Fix $e \in M_l \setminus \set{0}$. If $\pm e = v + \tau(v)$ for some $v \in N_l$, then projecting onto $N_l$ gives $v = 0$, and then $\pm e = \tau(0) = 0$, a contradiction. So $e \notin B$ and $- e \notin B$. It remains to show that $\sup_Q J < \infty$ for $Q = \set{v + \tau(v) + se : v \in N_l,\, s \ge 0}$, and by Lemma \ref{lem:infinity} it suffices to show that $\set{u \in Q : \norm[\alpha]{u} = 1}$ is compact. The map $\Psi(v,s) = v + \tau(v) + se$ is continuous and positive homogeneous on $N_l \times [0,\infty)$, and $\Psi(v,s) = 0$ implies $v = 0$ by projecting onto $N_l$, and then $s = 0$. So $\Psi$ does not vanish on the compact set $S^+ = \set{(v,s) \in N_l \times [0,\infty) : \norm[\alpha]{v}^2 + s^2 = 1}$. Since every $u \in Q \setminus \set{0}$ is a positive multiple of $\Psi(v,s)$ for some $(v,s) \in S^+$,
\[
\set{u \in Q : \norm[\alpha]{u} = 1} = \set{\frac{\Psi(v,s)}{\norm[\alpha]{\Psi(v,s)}} : (v,s) \in S^+},
\]
which is compact as the continuous image of a compact set. Now Proposition \ref{prop:PS} and Theorem \ref{thm:link2} give a critical value $c \ge \inf_A J > 0$.
\end{proof}

\begin{proof}[Proof of Theorem \ref{thm:first}]
$(i)$ Since $\max \set{a,b} < \lambda_1$, \eqref{I} and \eqref{eigen-ineq} with $l = 0$ give
\[
I(u,a,b) \ge \left(1 - \frac{(\max \set{a,b} + \alpha)^+}{\lambda_1 + \alpha}\right) \norm[\alpha]{u}^2 \quad \forall u \in \HH,
\]
so Lemma \ref{lem:positivity} with $K = \HH$ gives $\rho, \beta > 0$ such that $J(u) \ge \beta$ for $\norm[\alpha]{u} = \rho$. Fix $e \in \HH \setminus \set{0}$. Then $J(te) \to - \infty$ as $t \to \infty$ by Lemma \ref{lem:infinity} applied to the cone $\set{te : t \ge 0}$. Since $J(0) = 0$ and $J$ satisfies the \PS{c} condition for all $c$ by Proposition \ref{prop:PS}, the mountain pass theorem of Ambrosetti and Rabinowitz \cite{MR0370183} gives a critical value $c \ge \beta > 0$.

$(ii)$ We apply Theorem \ref{thm:link1} with $N = N_1 = E_1$, $M = M_1$, and $\theta = 0$. The space $E_1$ is spanned by $\varphi_1 > 0$. For $t > 0$, $(t \varphi_1)^- = 0$ and hence
\[
I(t \varphi_1,a,b) = t^2\, \big[\EL(\varphi_1,\varphi_1) - b \pnorm{\varphi_1}^2\big] = t^2\, (\lambda_1 - b) \pnorm{\varphi_1}^2 \le 0
\]
since $b \ge \lambda_1$, and similarly $I(- t \varphi_1,a,b) = t^2\, (\lambda_1 - a) \pnorm{\varphi_1}^2 \le 0$ since $a \ge \lambda_1$. So $\sup_{N_1} J = 0$ since $G \ge 0$. Since $\max \set{a,b} < \lambda_2$, \eqref{I} and \eqref{eigen-ineq} with $l = 1$ show that $K = M_1$ satisfies the hypotheses of Lemma \ref{lem:positivity}, so $\inf_A J > 0$ for $A = \set{w \in M_1 : \norm[\alpha]{w} = \rho}$ with $\rho > 0$ sufficiently small. Fixing $e \in M_1 \setminus \set{0}$, $\sup_Q J < \infty$ for $Q = \set{t \varphi_1 + se : t \in \R,\, s \ge 0}$ by Lemma \ref{lem:infinity}. So Proposition \ref{prop:PS} and Theorem \ref{thm:link1} give a critical value $c \ge \inf_A J > 0$.
\end{proof}

\end{document}